\documentclass[a4paper, twoside, 11pt, english]{article}

\usepackage[T1]{fontenc}
\usepackage[utf8]{inputenc}
\usepackage{etoolbox}
\usepackage{amsmath,amsthm,amssymb,stmaryrd}
\usepackage{amssymb}
\usepackage{mathtools}
\usepackage[ttscale=.875]{libertine}
\usepackage[libertine]{newtxmath}
\usepackage[numbers,sort&compress]{natbib}
\usepackage{comment}
\usepackage{ifthen}
\usepackage{algpseudocode}
\usepackage{algorithm2e}
\usepackage{multicol}
\usepackage{multirow}
\usepackage{fancyhdr, titlesec, url, enumerate, microtype,setspace}
\usepackage{tikz-qtree,varwidth}
\usepackage{youngtab}
\usepackage{ytableau}
\usepackage[english]{babel}
\usepackage{hyperref}
\usepackage[all,knot,poly]{xy}
\usepackage{tikz, tikz-3dplot, pgfplots}
\usepackage[normalem]{ulem}
\usepackage{graphicx}
\usepackage{float}
\usetikzlibrary{decorations.pathreplacing}
\usetikzlibrary[positioning, patterns]
\usetikzlibrary{arrows.meta}

\usetikzlibrary{calc}
\CompileMatrices
\titleformat{\section}[block]
  {\scshape\filcenter\Large}{\thesection.}{.5em}{}
\titleformat{\subsection}[runin]
  {\bfseries}{\thesubsection.}{.5em}{}[.]
\titleformat{\subsubsection}[runin]
  {\bfseries}{\thesubsubsection.}{.5em}{}[.]
\titlespacing{\subsubsection}{0pt}{10pt}{.5em}

\newtheoremstyle{ntheorem}
  {\topsep}
  {\topsep}
  {\itshape}
  {0pt}
  {\bfseries}
  {.}
  {.5em}
  {\thmname{#1}\thmnumber{ #2}\thmnote{ (#3)}}

\theoremstyle{ntheorem}
\newtheorem{theorem}[subsubsection]{Theorem}
\newtheorem{proposition}[subsubsection]{Proposition}
\newtheorem{lemma}[subsubsection]{Lemma}
\newtheorem{corollary}[subsubsection]{Corollary}

\theoremstyle{definition}

\newtheorem{example}[subsubsection]{Example}
\newtheorem{remark}[subsubsection]{Remark}

\fancypagestyle{plain}{%
  \fancyhf{}%
  \fancyfoot[LE,RO]{\thepage}%
}

\newcount\hh
\newcount\mm
\mm=\time
\hh=\time
\divide\hh by 60
\divide\mm by 60
\multiply\mm by 60
\mm=-\mm
\advance\mm by \time
\newcommand{\hhmm}{\number\hh:\ifnum\mm<10 0\fi\number\mm}

\UseTips
\SelectTips{eu}{11}

\newdir{ >}{{}*!/-10pt/@{>}}
\newdir{ -}{{}*!/-10pt/@{}}
\newdir{> }{{}*!/+10pt/@{>}}

\makeatletter

\xyletcsnamecsname@{dir4{}}{dir{}}
\xydefcsname@{dir4{-}}{\line@ \quadruple@\xydashh@}
\xydefcsname@{dir4{.}}{\point@ \quadruple@\xydashh@}
\xydefcsname@{dir4{~}}{\squiggle@ \quadruple@\xybsqlh@}
\xydefcsname@{dir4{>}}{\Tttip@}
\xydefcsname@{dir4{<}}{\reverseDirection@\Tttip@}

\xydef@\quadruple@#1{%
  \edef\Drop@@{%
    \dimen@=#1\relax
    \dimen@=.5\dimen@
    \A@=-\sinDirection\dimen@
    \B@=\cosDirection\dimen@
    \setboxz@h{%
      \setbox2=\hbox{\kern3\A@\raise3\B@\copy\z@}%
      \dp2=\z@ \ht2=\z@ \wd2=\z@ \box2
      \setbox2=\hbox{\kern\A@\raise\B@\copy\z@}%
      \dp2=\z@ \ht2=\z@ \wd2=\z@ \box2
      \setbox2=\hbox{\kern-\A@\raise-\B@\copy\z@}%
      \dp2=\z@ \ht2=\z@ \wd2=\z@ \box2
      \setbox2=\hbox{\kern-3\A@\raise-3\B@\noexpand\boxz@}%
      \dp2=\z@ \ht2=\z@ \wd2=\z@ \box2
    }%
    \ht\z@=\z@ \dp\z@=\z@ \wd\z@=\z@ \noexpand\styledboxz@
  }%
}

\xydef@\Tttip@{%
  \kern2pt \vrule height2pt depth2pt width\z@
  \Tttip@@ \kern2pt \egroup
  \U@c=0pt \D@c=0pt \L@c=0pt \R@c=0pt \Edge@c={\circleEdge}%
  \def\Leftness@{.5}\def\Upness@{.5}%
  \def\Drop@@{\styledboxz@}%
  \def\Connect@@{\straight@{\dottedSpread@\jot}}%
}

\xydef@\Tttip@@{%
  \dimen@=.25\dimen@
  \B@=\cosDirection\dimen@
  \setboxz@h\bgroup
  \reverseDirection@\line@
  \wdz@=\z@ \ht\z@=\z@ \dp\z@=\z@
  {\vDirection@(1,-1)\xydashl@ \xyatipfont\char\DirectionChar}%
  {\vDirection@(1,+1)\xydashl@ \xybtipfont\char\DirectionChar}%
}

\gdef\ar@form{%
  \ifx \space@\next \expandafter\DN@\space{\xyFN@\ar@form}%
  \else\ifx ^\next \DN@ ^{\xyFN@\ar@style}\edef\arvariant@@{\string^}%
  \else\ifx _\next \DN@ _{\xyFN@\ar@style}\edef\arvariant@@{\string_}%
  \else\ifx 0\next \DN@ 0{\xyFN@\ar@style}\def\arvariant@@{0}%
  \else\ifx 1\next \DN@ 1{\xyFN@\ar@style}\def\arvariant@@{1}%
  \else\ifx 2\next \DN@ 2{\xyFN@\ar@style}\def\arvariant@@{2}%
  \else\ifx 3\next \DN@ 3{\xyFN@\ar@style}\def\arvariant@@{3}%
  \else\ifx 4\next \DN@ 4{\xyFN@\ar@style}\def\arvariant@@{4}%
  \else\ifx \bgroup\next \let\next@=\ar@style
  \else\ifx [\next \DN@[##1]{\ar@modifiers{[##1]}}
  \else\ifx *\next \DN@ *{\ar@modifiers}%
  \else\addLT@\ifx\next \let\next@=\ar@slide
  \else\ifx /\next \let\next@=\ar@curveslash
  \else\ifx (\next \let\next@=\ar@curveinout 
  \else\addRQ@\ifx\next \addRQ@\DN@{\ar@curve@}%
  \else\addLQ@\ifx\next \addLQ@\DN@{\xyFN@\ar@curve}%
  \else\addDASH@\ifx\next \addDASH@\DN@{\defarstem@-\xyFN@\ar@}%
  \else\addEQ@\ifx\next \addEQ@\DN@{\def\arvariant@@{2}\defarstem@-\xyFN@\ar@}%
  \else\addDOT@\ifx\next \addDOT@\DN@{\defarstem@.\xyFN@\ar@}%
  \else\ifx :\next \DN@:{\def\arvariant@@{2}\defarstem@.\xyFN@\ar@}%
  \else\ifx ~\next \DN@~{\defarstem@~\xyFN@\ar@}%
  \else\ifx !\next \DN@!{\dasharstem@\xyFN@\ar@}%
  \else\ifx ?\next \DN@?{\ar@upsidedown\xyFN@\ar@}%
  \else \let\next@=\ar@error
  \fi\fi\fi\fi\fi\fi\fi\fi\fi\fi\fi\fi
  \fi\fi\fi\fi\fi\fi\fi\fi\fi\fi\fi \next@
}

\makeatother

\newcommand{\ntri}{\ntriangleleft}
\newcommand{\fl}{\rightarrow}

\newcommand{\qfl}{\xymatrix@1@C=10pt{\ar@4[r]&}}

\DeclareMathOperator{\NF}{NF}

\newcommand{\Catalan}{\mathrm{Cat}}

\newcommand{\RowGen}{\mathsf{Row}}
\newcommand{\FullRow}{\mathsf{FullRow}}

\newcommand{\supp}{\operatorname{supp}}
\newcommand{\Styl}{\mathrm{Styl}}

\renewcommand{\phi}{\varphi}
\renewcommand{\epsilon}{\varepsilon}
\renewcommand{\leq}{\leqslant}
\renewcommand{\geq}{\geqslant}

\newcommand{\Ar}{\mathcal{A}}

\newcommand{\Rr}{\mathcal{R}}

\newcommand{\A}{\mathbf{A}}
\newcommand{\B}{\mathbf{B}}
\newcommand{\C}{\mathbf{C}}
\newcommand{\D}{\mathbf{D}}
\newcommand{\E}{\mathbf{E}}
\newcommand{\F}{\mathbf{F}}

\newcommand{\HH}{\mathbf{H}}
\newcommand{\KK}{\mathbf{K}}
\newcommand{\LL}{\mathbf{L}}

\newcommand{\M}{\mathbf{M}}

\providecommand{\R}{}
\renewcommand{\R}{\mathbf{R}}

\newcommand{\insr}[1]{%
  \;\raisebox{0.1em}{\rotatebox[origin=c]{180}{$\rightsquigarrow$}}_{#1}\;}

\makeatletter
\newcommand{\blfootnote}{\xdef\@thefnmark{}\@footnotetext}
\makeatother

\begin{document}
\thispagestyle{empty}

\begin{center}

\begin{doublespace}
\begin{huge}
{\scshape Full-row presentations and biautomatic\\
structures for Catalan monoids}
\end{huge}

\bigskip
\hrule height 1.5pt 
\bigskip

\begin{Large}
{\scshape Nohra Hage }
\end{Large}

\vspace{0.5cm} 

\end{doublespace}

\vspace{1cm} 

\begin{small}\begin{minipage}{14cm}
\noindent\textbf{Abstract -- }
We construct a finite, reduced, convergent presentation for
every Catalan monoid of finite rank.
The generators are indexed by nonempty, strictly increasing rows.
The rewriting rules are defined by a single formula using
union, intersection, and shift on row supports.
Each ordered pair of rows that does not form a full
$N$-tableau rewrites to the normal form of its product.
The normal forms are precisely the row-generator readings
of full $N$-tableaux.
We give single-pass procedures for multiplying a normal form
by a row generator on either side.
The resulting finite-state transducers yield an explicit
biautomatic structure with uniqueness.
We deduce algorithms for normalization, multiplication,
the word problem, and one-sided divisibility.
\medskip

\medskip

\smallskip\noindent\textbf{M.S.C. 2020 -- Primary:} 20M05, 68Q42. \textbf{Secondary:} 20M20, 20M35, 68Q45.
\end{minipage}\end{small}

\begin{small}\begin{minipage}{12cm}
\renewcommand{\contentsname}{}
\setcounter{tocdepth}{1}
\tableofcontents
\end{minipage}
\end{small}
\end{center}

\tikzset{every tree node/.style={minimum width=1em,draw,circle},
         blank/.style={draw=none},
         edge from parent/.style=
         {draw,edge from parent path={(\tikzparentnode) -- (\tikzchildnode)}},
         level distance=0.8cm}
\vspace{0.5cm}

\section{Introduction}
\label{S:Intro}

The \emph{Catalan monoid}~$\Catalan_n$ consists of the
order-preserving, order-decreasing transformations of
$\{0,\ldots,n\}$, and its cardinality is the~$(n+1)$st
Catalan number. Higgins studied the combinatorics of these
monoids~\cite{Higgins93}, and Solomon described their
presentations and their relation to monoids of local
endomorphisms~\cite{Solomon96}.
Catalan monoids are $\mathcal J$-trivial, and every finite
$\mathcal J$-trivial monoid is a quotient of a submonoid of
one of them~\cite{Pin86}. This connects them with Simon's
characterization of piecewise testable languages~\cite{Simon75}.
They are also the Hecke--Kiselman monoids of linearly oriented
paths and hence quotients of $0$-Hecke monoids
\cite{GanyushkinMazorchuk11}. Their algebras admit descriptions
as incidence algebras~\cite{HivertThiery09,Grensing12,MargolisSteinberg18}
and categorifications by finitary additive $2$-categories
\cite{GrensingMazorchuk14}.

Several constructions describe normal forms and multiplication
in Catalan monoids.
Grensing used projection functors for linearly oriented
quivers of type~$A$ to give interval normal forms and
multiplication formulas~\cite{Grensing12}. Denton obtained
canonical pattern-avoiding representatives through the
$0$-Hecke quotient~\cite{Denton13}.
For Hecke--Kiselman algebras of finite simple oriented graphs,
M\c{e}cel and Okni\'nski constructed Gr\"obner bases and showed
that the normal words form regular languages~\cite{MecelOkninski19}.
Aragona and D'Andrea described normal forms up to commutations
of disconnected generators and gave a procedure for selecting
lexicographically minimal representatives~\cite{AragonaDAndrea20}.
Lebed used diagrams and integer sequences to solve the Catalan
word problem efficiently~\cite{Lebed25}. Luo, Jin, and Zhang
gave a finite convergent presentation on the standard letter
generators~\cite{LuoJinZhangCatalan}.

Our approach uses tableau models and the rewriting systems
associated with them.
The \emph{plactic monoid} is defined by the Knuth relations,
which identify precisely the words that give the same
semistandard Young tableau under Schensted insertion
\cite{Schensted61,Knuth70,LascouxSchutzenberger81}.
These tableaux occur in the study of Schur functions
and the Littlewood--Richardson rule
\cite{Fulton97,Hage26,Hage25,Hage2022RSK,Hage2021Super}.
Tableau generators have also proved useful in rewriting theory.
Row and column generators have been used to construct
Gr\"obner--Shirshov bases for plactic algebras
\cite{BokutChenChenLi15}.
Column generators yield finite convergent presentations
and biautomatic structures for plactic monoids of finite rank
\cite{Hage15, CainGrayMalheiro15,CainGrayMalheiro19}.
Related constructions occur for other plactic-like monoids
\cite{CainGrayMalheiro15b,HageMalbos22,HageTableaux26}.
The \emph{stylic monoid}~$\Styl_n$, introduced by Abram and
Reutenauer, is obtained from the plactic monoid on~$n$ letters
by adding the idempotent relations~$xx=x$ on the letter
generators~\cite{AbramReutenauerStylic}.
Its elements are represented uniquely by \emph{$N$-tableaux}.
Luo, Jin, and Zhang constructed finite convergent presentations
of stylic monoids by introducing one generator for each nonempty
row. They used these presentations to obtain biautomatic
structures~\cite{LuoJinZhangStylic}.
Volkov showed that the Catalan monoid~$\Catalan_n$ is a quotient
of~$\Styl_n$~\cite{Volkov2022identities}.
The quotient morphism~$\Phi\colon\Styl_n\to\Catalan_n$ sends each
letter~$i$ to the elementary transformation mapping~$i$ to~$i-1$
and fixing every other point.
Distinct $N$-tableaux may have the same image under~$\Phi$.
Stein described these identifications through the
\emph{full-core construction}~\cite{Stein26}.
The construction keeps the bottom row and proceeds upwards.
It deletes each entry~$x$ if~$x-1$ is absent from the
row immediately below.
The resulting full $N$-tableau is called the \emph{full core}.
It represents the same Catalan transformation as the original
tableau.
Two $N$-tableaux have the same image under~$\Phi$ if and only if
their full cores coincide. Thus each Catalan transformation
is represented by a unique full $N$-tableau~\cite[Corollaries~8.9 and~8.10]{Stein26}.
The row-generator readings of these full tableaux give the
normal forms of our presentation.

We use the same operations on row supports to define the
rewriting rules and to multiply a normal form by a row
generator on either side.
Theorem~\ref{T:FullRowConvergence} gives a finite, reduced,
convergent presentation of~$\Catalan_n$ on generators indexed
by nonempty rows. Each rule replaces a reducible pair of row
generators by the normal form of their product.
For an ordered pair of rows with supports~$u$ and~$v$,
the full $N$-tableau representing their product has at
most two rows.
The bottom row has support~$u\cup v$.
The upper row has support~$u\cap(v+1)$, where
$v+1:=\{x+1\mid x\in v\}$.
We omit the upper row when this intersection is empty.
We establish Tietze equivalence with the convergent letter
presentation in Proposition~\ref{P:FullRowTietzeEquivalence}.
We count the generators and rewriting rules in
Proposition~\ref{P:FullRowCounts}.
Proposition~\ref{P:GeodesicRowLength} shows that the full-row
normal forms are geodesic and that their length is the maximum
displacement of the corresponding transformation.
We compare the two families of normal forms in
Subsection~\ref{SS:ComparisonCatalanPresentations}.

Every finite monoid admits a biautomatic structure with
uniqueness by choosing one representative word for each
element. Theorem~\ref{T:FullRowBiautomaticity} gives such a
structure for~$\Catalan_n$ using the full-row normal forms.
We construct explicit multiplier transducers uniformly in the
rank. For left multiplication by a row generator, we read the
rows from top to bottom. For right multiplication, we read
them from bottom to top. Each procedure makes a single pass
through the normal form and carries at most one row.
In Subsection~\ref{S:AlgorithmicConsequences}, we iterate
these procedures to normalize words, multiply normal forms,
and solve the word problem.
We also use the right and left Cayley graphs to decide
one-sided divisibility and find shortest witnesses over
the row generators.

The choice of row generators also facilitates the study of
relations among rewriting paths.
In their proof of confluence for the letter presentation,
Luo, Jin, and Zhang distinguish ten cases according to the
families of rules involved in a critical branching~\cite[Theorem~3.1]{LuoJinZhangCatalan}.
The full-row rules have distinct sources of length~$2$, so
every critical branching occurs on a triple of row generators.
In Proposition~\ref{P:UniformFullRowConfluence}, we obtain
a confluence diagram for each of these branchings by the
same computation.
Adjoining a relation between the two paths in each diagram
gives a \emph{coherent presentation}. This provides a starting
point for constructing a \emph{polygraphic resolution} to study
the homotopical and homological properties of the monoid
\cite{GaussentGuiraudMalbos15,GuiraudMalbos12advances}.
Tableau presentations have already led to explicit coherent
presentations for plactic and stylic monoids
\cite{HageMalbos17,HageStylic26}. The same methods could be
applied to Catalan monoids using the full-row presentation.
This work forms part of a broader programme on rewriting
and higher-dimensional rewriting for monoids, including
Artin--Tits monoids and monoids with Garside families
\cite{GaussentGuiraudMalbos15,CurienDuricGuiraud23},
plactic monoids of various types
\cite{HageMalbos17,Meha2021},
and other plactic-like monoids~\cite{HageTableaux26,HageMalbos22,HageStylic26}.

The paper is organized as follows.
Section~\ref{S:TableauxPreliminaries} recalls the tableau models
of stylic and Catalan monoids and the full-core construction
relating them.
Section~\ref{S:Full-row presentation} constructs the full-row
presentation, proves its convergence, and compares it with
the convergent letter presentation.
Section~\ref{S:BiautomaticCatalan} constructs the left and
right multiplier transducers and establishes biautomaticity.
It also gives algorithms for normalization, multiplication,
the word problem, and one-sided divisibility.

\paragraph{Notation.}
Fix an integer~$n\geq1$ and set $[n]:=\{1,\ldots,n\}$ and
$[n]_0:=\{0,\ldots,n\}$, each with its natural order.
For an alphabet~$X$, let~$X^\ast$ denote the free monoid
on~$X$, with concatenation as product and the empty
word~$\varepsilon$ as identity.
For a word~$u=x_1\cdots x_q\in X^\ast$, define its
\emph{length} over~$X$ by~$\ell(u):=q$ and its
\emph{support} by~$\supp(u):=\{x_1,\ldots,x_q\}\subseteq X$.
In particular, $\ell(\varepsilon)=0$ and
$\supp(\varepsilon)=\varnothing$.
For a nonempty word~$u\in[n]^\ast$, write
$\min(u):=\min(\supp(u))$.
For a finite set~$A$, write~$|A|$ for its cardinality.
For a set~$A\subseteq\mathbb Z$ and an integer~$q$, set
$A+q:=\{a+q\mid a\in A\}$ and~$A-q:=A+(-q)$.

\section{Stylic monoids, \texorpdfstring{$N$}{N}-tableaux, and Catalan monoids}
\label{S:TableauxPreliminaries}

We recall the tableau model of stylic monoids introduced by Abram and Reutenauer~\cite{AbramReutenauerStylic} and the full-core construction of Stein~\cite{Stein26} describing their Catalan quotients. We also explain how to recover the rows of a full $N$-tableau
from the corresponding Catalan transformation.

\subsection{Stylic monoids, \texorpdfstring{$N$}{N}-tableaux and right insertion}
\label{SS:StylicMonoid}

By~\cite[Theorem~8.1]{AbramReutenauerStylic}, the
\emph{stylic monoid of rank~$n$}, denoted by~$\Styl_n$,
is the monoid generated by~$[n]$ subject to the \emph{Knuth relations}
\begin{align*}
zxy&=xzy \quad \text{ for  }\quad 1\leq x\leq y<z\leq n,\\
yzx&=yxz \quad \text{ for }\quad 1\leq x<y\leq z\leq n,
\end{align*}
and the \emph{idempotent relations}
\[
xx=x
\qquad\text{for }x\in[n].
\]
We write~$u=_{\Styl_n}v$ when two words represent the same
stylic element.

A \emph{row} is a nonempty word~$u=x_1\cdots x_k$ over~$[n]$
such that~$x_1<\cdots<x_k$.
Since a row is determined by its support, we identify it
with the corresponding subset of~$[n]$ whenever we use
set notation.
Set
\[
\Rr_n
:=
\{u\in[n]^\ast\mid u\text{ is a nonempty row}\}.
\]
Every nonempty subset of~$[n]$ determines one row, hence
$|\Rr_n|=2^n-1$.
For rows~$u, v$ in~$\Rr_n$, write~$u\triangleleft v$ if and only if~$u\subseteq v$ and~$\min(v)<\min(u)$.

An \emph{$N$-tableau} is a finite left-justified array of boxes filled with letters of~$[n]$, whose
rows (resp. columns) increase strictly from left to right (resp. from bottom to top), and in which each
row is contained in the row immediately below it.
We also allow the empty tableau.
Number the rows from bottom to top as~$u_1,\ldots,u_m$.
The conditions above are equivalent to~$u_{i+1}\triangleleft u_i$, for~$1\leq i<m$.
The \emph{row reading} of~$T$ is the letter word~$\R(T):=u_m u_{m-1}\cdots u_1$,
obtained by reading each row from left to right and the
rows from top to bottom.
The empty tableau has row reading~$\varepsilon$.

\begin{example}
\label{E:RunningNTableau}
For~$n=4$, consider
\ytableausetup{boxsize=1em}
\[
T=
\begin{ytableau}
4 & \none & \none \\
3 & 4 & \none \\
1 & 3 & 4
\end{ytableau}.
\]
Its rows, from bottom to top, are~$134$, $34$, and~$4$.
They satisfy~$4\triangleleft34\triangleleft134$, and~$\R(T)=434134$.
\end{example}

We now recall \emph{right $N$-insertion} from
\cite[Section~6.1]{AbramReutenauerStylic}.
First consider a single row~$u$. Inserting a letter~$x$ into~$u$ gives the increasing row with support~$u\cup\{x\}$. If~$u$ contains a letter strictly greater than~$x$, let~$y$ be the smallest such letter. A copy of~$y$ is \emph{bumped}, and~$y$ remains in the row. Otherwise, no letter is bumped.
To insert~$x$ into a nonempty $N$-tableau~$T$, begin with
the bottom row. If no letter is bumped, stop. If a letter~$y$ is bumped, insert~$y$ into the row above by the same rule. If there is no row above, create a new top row consisting of~$y$ and stop.
Inserting~$x$ into the empty tableau gives the single row~$x$.
The result, denoted by~$T\insr{}x$, is again an $N$-tableau~\cite[Proposition~6.1]{AbramReutenauerStylic}.

For~$w=x_1\cdots x_k\in[n]^\ast$, define~$N(w)$ by
successively inserting~$x_1,\ldots,x_k$ into the empty
tableau, in that order.
Thus~$N(\varepsilon)$ is empty and~$N(wx)=N(w)\insr{}x$.
By~\cite[Theorem~7.1]{AbramReutenauerStylic}, two words
$u,v\in[n]^\ast$ satisfy~$u=_{\Styl_n}v$ if and only if
$N(u)=N(v)$.
For every $N$-tableau~$T$, one has~$N(\R(T))=T$
by~\cite[Lemma~7.5]{AbramReutenauerStylic}.
Hence $N$-tableaux give unique representatives of stylic elements,
and~$\R(N(w))$ represents the same element as~$w$.

\begin{example}
\label{E:RunningNInsertion}
Insert~$2$ into the tableau~$T$ of
Example~\ref{E:RunningNTableau}.
The bottom row~$134$ becomes~$1234$ and bumps~$3$.
The next row~$34$ already contains~$3$, so it remains
unchanged but bumps~$4$.
The top row~$4$ remains unchanged and produces no bump.
Thus
\[
T\insr{}2\;=\;
\begin{ytableau}
4 & \none & \none & \none \\
3 & 4 & \none & \none \\
1 & 2 & 3 & 4
\end{ytableau}.
\]
\end{example}

\subsection{Catalan monoids}
\label{SS:CatalanMonoid}

The \emph{Catalan monoid of rank~$n$}, denoted
by~$\Catalan_n$, consists of the order-preserving,
order-decreasing transformations of~$[n]_0$,~\cite{Higgins93,Solomon96}.
Thus~$\alpha\in\Catalan_n$ satisfies
\[
y\alpha\leq y,
\qquad
y\alpha\leq z\alpha\quad\text{whenever }y\leq z.
\]
We write transformations on the right and compose them
by~$y(\alpha\beta)=(y\alpha)\beta$.
Every element of~$\Catalan_n$ fixes~$0$.
By~\cite[Theorem~3.1]{Higgins93}, its cardinality is
\[
|\Catalan_n|
=\frac{1}{n+2}\binom{2n+2}{n+1}.
\]
For~$i\in[n]$, let~$\epsilon_i$ be the transformation
\[
y\epsilon_i=
\begin{cases}
i-1,&y=i,\\
y,&y\neq i.
\end{cases}
\]

\begin{example}
\label{E:RunningCatalanTransformation}
For~$n=4$, the transformation
\[
\alpha=
\begin{pmatrix}
0&1&2&3&4\\
0&0&2&2&2
\end{pmatrix}
\]
belongs to~$\Catalan_4$.
It sends~$0,1$ to~$0$, sends~$2,3,4$ to~$2$, and is
illustrated by
\[
\begin{tikzpicture}[
  x=1cm,y=1cm,>=stealth,
  baseline=(current bounding box.center)
]
  \foreach \i in {0,...,4} {
    \node (s\i) at (\i,0) {$\i$};
    \node (t\i) at (\i,-1.2) {$\i$};
  }
  \node at (-0.9,0) {$y$};
  \node at (-0.9,-1.2) {$y\alpha$};
  \draw[->] (s0) -- (t0);
  \draw[->] (s1) -- (t0);
  \draw[->] (s2) -- (t2);
  \draw[->] (s3) -- (t2);
  \draw[->] (s4) -- (t2);
\end{tikzpicture}
\]
\end{example}

The classical letter presentation of the Catalan monoid is given
in~\cite{Solomon96}. We use an equivalent presentation obtained
by adjoining the longer interval relations used in the finite
convergent completion of Luo, Jin, and Zhang
\cite[Section~3]{LuoJinZhangCatalan}.
The monoid~$\Catalan_n$ is generated by~$[n]$, with each
letter~$i$ representing~$\epsilon_i$, and has defining relations
\begin{equation}
\label{eq:CatalanLetterRelations}
\begin{aligned}
ii
&=i,
&&1\leq i\leq n,
\\
ji
&=ij,
&&1\leq i<j\leq n,\quad j-i\geq2,
\\
i\bigl(k(k-1)\cdots i\bigr)
&=k(k-1)\cdots i,
&&1\leq i<k\leq n,
\\
\bigl(k(k-1)\cdots i\bigr)k
&=k(k-1)\cdots i,
&&1\leq i<k\leq n.
\end{aligned}
\end{equation}
When~$k=i+1$, the last two families are the relations between
consecutive letters. For~$k>i+1$, they follow from these relations
and the commutation relations.
With our convention, $\Catalan_n$ corresponds to the monoid
denoted by~$C_{n+1}$ in~\cite{LuoJinZhangCatalan}.

\subsection{The full-core construction}
\label{SS:FullCoreConstruction}
The elementary transformations~$\epsilon_i$ are idempotent
and satisfy the Knuth relations~\cite[Lemma~2]{Volkov2022identities}.
Hence the map~$i\longmapsto\epsilon_i$ induces a morphism
$\Phi\colon\Styl_n\longrightarrow\Catalan_n$.
Since the transformations~$\epsilon_i$ generate~$\Catalan_n$,
this morphism is surjective.
For~$w$ in~$[n]^\ast$, write~$\Phi(w)$ for the image of its
stylic class under~$\Phi$.
For an $N$-tableau~$T$, set~$\Phi(T):=\Phi(\R(T))$.

To describe the quotient map~$\Phi$ in terms of tableaux,
we use the \emph{tight positioning} introduced by Stein~\cite[Section~5]{Stein26}.
Keep the bottom row in its usual position and place the
remaining rows successively from bottom to top.
For each entry~$x$, choose the largest entry smaller
than~$x$ in the row immediately below and place~$x$
directly above it.
This lower entry is called the \emph{predecessor} of~$x$.
A predecessor always exists because the minimum of each
upper row is strictly larger than that of the row below.
Moreover, distinct entries in the same row have distinct
predecessors.
Indeed, if~$x<x'$ belong to an upper row, the lower row
also contains~$x$, since each row is contained in the row
below it.
The predecessor of~$x'$ is therefore at least~$x$,
whereas the predecessor of~$x$ is strictly smaller than~$x$.
The resulting vertical chains are called \emph{tight columns}.
Every cell belongs to exactly one tight column, which extends
down to the bottom row.
This positioning preserves the rows and their row reading.
Within a tight column, entries strictly increase from bottom
to top.
A \emph{gap} occurs when two successive entries differ by
more than one.
An $N$-tableau is \emph{full} if its tight columns have no
gaps, that is, if each consists of consecutive integers.
The empty tableau is full.

\begin{lemma}
\label{L:LocalFullness}
Let~$T$ be an $N$-tableau with rows~$u_1,\ldots,u_m$
numbered from bottom to top.
Then~$T$ is full if and only if~$u_{i+1}-1\subseteq u_i$
for every~$1\leq i<m$.
\end{lemma}

\begin{proof}
If~$T$ is full, every tight column consists of consecutive
integers~\cite[Definitions~6.5--6.6 and Remark~6.7]{Stein26}.
Thus each entry~$x$ of~$u_{i+1}$ lies directly above~$x-1$
in~$u_i$, so~$u_{i+1}-1\subseteq u_i$ for every~$1\leq i<m$.

Conversely, suppose that~$u_{i+1}-1\subseteq u_i$ for
every~$1\leq i<m$.
For each entry~$x$ of~$u_{i+1}$, the row below contains~$x-1$.
Since this is the largest possible entry smaller than~$x$,
the tight positioning places~$x$ directly above~$x-1$
\cite[Lemma~5.9]{Stein26}.
Every tight column therefore consists of consecutive
integers, and~$T$ is full.
\end{proof}

\begin{example}
\label{E:RunningFullTableau}
The tableau~$T\insr{}2$ of
Example~\ref{E:RunningNInsertion} has tight positioning
\[
\begin{ytableau}
4 & \none & \none & \none \\
3 & 4 & \none & \none \\
1 & 2 & 3 & 4
\end{ytableau}
\quad\longmapsto\quad
\begin{ytableau}
\none & 4 & \none & \none \\
\none & 3 & 4 & \none \\
1 & 2 & 3 & 4
\end{ytableau}.
\]
Its tight columns, read from bottom to top, are
$(1)$, $(2,3,4)$, $(3,4)$, and~$(4)$.
Each consists of consecutive integers, so~$T\insr{}2$ is full.
This also follows from Lemma~\ref{L:LocalFullness}, since
$\{4\}-1=\{3\}\subseteq\{3,4\}$ and
$\{3,4\}-1=\{2,3\}\subseteq\{1,2,3,4\}$.
\end{example}

The \emph{full core}~$T^{\mathrm f}$ of an $N$-tableau~$T$
is obtained by retaining, in each tight column, the longest
consecutive segment starting at its bottom entry
\cite[Definition~6.9]{Stein26}.
Thus any entries above the first gap are removed.
The remaining rows are drawn in their usual left-justified
form, omitting any empty rows, which occur only at the top
\cite[Remark~6.12]{Stein26}.
Stein states the full-core theorem using the column reading
in tight positioning.
This reading is obtained by reading each column from top
to bottom and the columns from left to right.
It represents the same stylic element as the row
reading~$\R(T)$~\cite[Section~2, Definition~3.17 and Corollary~4.9]{Stein26}.

\begin{theorem}[{
\cite[Corollary~6.14, Theorem~7.11, and Corollary~8.9]{Stein26}
}]
\label{T:SteinFullCore}
Let~$T$ be an $N$-tableau on~$[n]$.
Its full core~$T^{\mathrm f}$ is a full $N$-tableau, and~$\Phi(T)=\Phi(T^{\mathrm f})$.
Moreover, $T\longmapsto\Phi(T)$ is a bijection from the
full $N$-tableaux on~$[n]$, including the empty tableau,
to~$\Catalan_n$.
\end{theorem}

In particular, $T$ is full if and only if~$T=T^{\mathrm f}$.
Moreover, two $N$-tableaux have the same Catalan image
if and only if their full cores coincide~\cite[Corollary~8.10]{Stein26}.

\begin{example}
\label{E:RunningFullCore}
The tableau~$T$ of Example~\ref{E:RunningNTableau} is
already tightly positioned.
Its first tight column has entries~$1,3,4$ and a gap
between~$1$ and~$3$.
We therefore remove both~$3$ and~$4$ from this column,
as indicated by the shaded cells:
\[
\begin{ytableau}
*(gray!20)4 & \none & \none \\
*(gray!20)3 & 4 & \none \\
1 & 3 & 4
\end{ytableau}
\quad\longmapsto\quad
\begin{ytableau}
\none & 4 & \none \\
1 & 3 & 4
\end{ytableau}
\quad\longmapsto\quad
T^{\mathrm f}=
\begin{ytableau}
4 & \none & \none \\
1 & 3 & 4
\end{ytableau}.
\]
The middle diagram shows the tight positioning of the full core.
Its columns are~$(1)$, $(3,4)$, and~$(4)$. Each consists of consecutive integers, so~$T^{\mathrm f}$ is full. The last diagram shows the same full core in its usual left-justified form.
\end{example}

For a full $N$-tableau~$T$ and~$y\in[n]$, let~$h_T(y)$
be the number of rows containing~$y$, and set~$h_T(0)=0$.
Since each row is contained in the row below it, the rows
containing~$y$ are precisely the bottom~$h_T(y)$ rows.

\begin{proposition}[{\cite[Corollary~8.3]{Stein26}}]
\label{P:FullTableauHeights}
Let~$T$ be a full $N$-tableau.
Then~$y\Phi(T)=y-h_T(y)$ for every~$y\in[n]_0$.
\end{proposition}

Thus the heights of~$T$ can be recovered directly from
the transformation~$\Phi(T)$.
The following corollary shows how these heights determine
the rows of~$T$.

\begin{corollary}
\label{C:RowsFromCatalanHeights}
Let~$\alpha\in\Catalan_n$, and set
$H(\alpha):=\max_{0\leq y\leq n}(y-y\alpha)$.
The unique full $N$-tableau representing~$\alpha$ has
$H(\alpha)$ rows, with its $i$th row from the bottom given by
\begin{equation}
\label{eq:RowsFromCatalanHeights}
R_i(\alpha)
:=
\{y\in[n]\mid y-y\alpha\geq i\}
\qquad\text{for }1\leq i\leq H(\alpha).
\end{equation}
For the identity transformation, $H(\alpha)=0$ and the
associated tableau is empty.
\end{corollary}

\begin{proof}
By Theorem~\ref{T:SteinFullCore}, there exists a unique full
$N$-tableau~$T$ representing~$\alpha$.
Proposition~\ref{P:FullTableauHeights} gives
$h_T(y)=y-y\alpha$ for every~$y\in[n]_0$.
Since each row is contained in the row below it, a letter~$y$
belongs to the $i$th row from the bottom if and only if
$h_T(y)\geq i$.
This gives~\eqref{eq:RowsFromCatalanHeights}.

If~$T$ is nonempty, every letter of its top row occurs
in every row.
Its number of rows is therefore
$\max_{y\in[n]_0}h_T(y)=H(\alpha)$.
If~$\alpha$ is the identity transformation, all these
heights are zero, so~$T$ is empty and~$H(\alpha)=0$.
\end{proof}

\begin{example}
\label{E:RunningFullTableauHeights}
The full core~$T^{\mathrm f}$ of
Example~\ref{E:RunningFullCore} has heights
\[
\begin{array}{c|ccccc}
y&0&1&2&3&4\\ \hline
h_{T^{\mathrm f}}(y)&0&1&0&1&2\\
y-h_{T^{\mathrm f}}(y)&0&0&2&2&2
\end{array}.
\]
By Proposition~\ref{P:FullTableauHeights}, the last row
gives the transformation~$\alpha$ of
Example~\ref{E:RunningCatalanTransformation}.
The row readings of~$T$ and~$T^{\mathrm f}$ are
$434134$ and~$4134$, respectively, so
$\Phi(434134)=\Phi(4134)=\alpha$.
These words represent distinct stylic elements because
their $N$-tableaux~$T$ and~$T^{\mathrm f}$ are different.
Conversely, the letters with positive displacement under~$\alpha$
are~$1,3,4$, and only~$4$ has displacement at least~$2$.
Formula~\eqref{eq:RowsFromCatalanHeights} therefore gives
$R_1(\alpha)=\{1,3,4\}$ and~$R_2(\alpha)=\{4\}$,
with~$H(\alpha)=2$.
\end{example}

\section{A full-row presentation for the Catalan monoid}
\label{S:Full-row presentation}

We construct a finite convergent presentation of the Catalan monoid
on row generators, with normal forms given by the row-generator
readings of full $N$-tableaux.
We count its generators and rewriting rules and compare it with
the convergent letter presentation.

\subsection{Convergent presentations of monoids}
\label{SS:ConvergentPresentations}

We recall the notions of string rewriting used in this article.
A general reference is~\cite{BookOtto93}.
Let~$X$ be an alphabet.
A \emph{string rewriting system} on~$X$ is a set
$R\subseteq X^\ast\times X^\ast$.
An element~$\beta=(u,v)$ of~$R$ is a \emph{rewriting rule},
written~$\beta\colon u\fl v$.
The words~$u$ and~$v$ are its source and target, respectively.
Applying~$\beta$ in a context gives a \emph{one-step reduction}
$wuw'\fl wvw'$ for~$w,w'\in X^\ast$.
Such a step is specified by the rule and its left and right
contexts, and is denoted by~$w\beta w'$.
We write~$\fl_R$ for the resulting one-step reduction relation
on~$X^\ast$, and~$\fl_R^\ast$ for its reflexive and transitive
closure.
A \emph{rewriting path} is a finite sequence of composable
one-step reductions.
We also allow the empty path at any word.
A word is \emph{irreducible} if no rewriting rule applies to it.
A \emph{normal form} of a word~$u$ is an irreducible word~$v$
such that~$u\fl_R^\ast v$.
The congruence generated by~$R$, denoted by~$\approx_R$, is
the reflexive, symmetric, and transitive closure of~$\fl_R$.
The pair~$(X,R)$ is a \emph{rewriting presentation} of the
quotient monoid~$X^\ast/{\approx_R}$.
It is \emph{finite} if both~$X$ and~$R$ are finite.

The system~$R$ is \emph{terminating} if it admits no infinite
sequence of one-step reductions.
It is \emph{reduced} if, for every rule~$\beta\colon u\fl v$,
the target~$v$ is irreducible with respect to~$R$, and the
source~$u$ is irreducible with respect to~$R\setminus\{\beta\}$.
A \emph{branching} is a pair~$(f,g)$ of rewriting paths with
a common source.
It is \emph{local} if both paths consist of a single rewriting
step.
A local branching is \emph{aspherical} if~$f=g$.
For~$f\ne g$, it is \emph{disjoint} if the two rewriting
steps act on disjoint factors of their common source,
and \emph{overlapping} otherwise.
An overlapping local branching is \emph{critical} if it cannot
be obtained from another overlapping local branching by adding
common left and right contexts that are not both empty.
A branching~$(f,g)$ is \emph{confluent} if the targets of~$f$
and~$g$ admit rewriting paths to a common word.
The system~$R$ is \emph{locally confluent} if every local
branching is confluent, and \emph{confluent} if every branching
is confluent.
It is \emph{convergent} if it is terminating and confluent.
In that case, every word~$w$ has a unique normal form,
denoted by~$\NF_R(w)$ or simply by~$\NF(w)$ when there
is no ambiguity.
Two words represent the same element of the presented
monoid if and only if their normal forms coincide.
Newman's lemma states that a terminating rewriting system is
confluent if and only if it is locally confluent
\cite{Newman42,BookOtto93}.
Aspherical and disjoint branchings are always confluent,
and every overlapping local branching is obtained from a
critical one by adding a common context.
Consequently, to prove convergence of a terminating system,
it suffices to prove confluence of its critical branchings.

We also recall Tietze transformations of finite rewriting
presentations~\cite{BookOtto93}.
Let~$(X,R)$ be such a presentation.
We consider the following operations:
\begin{enumerate}[\bf i)]
\item adjoining a rule~$\beta\colon u\fl v$ such that
$u\approx_R v$, or deleting a rule~$\beta\colon u\fl v$
of~$R$ such that~$u\approx_{R\setminus\{\beta\}}v$;

\item adjoining a new generator~$x$ together with a defining
rule~$x\fl w$ or~$w\fl x$, where~$w$ is a word in the
existing generators, or eliminating such a generator by
substituting~$w$ for~$x$ in all other rules and then removing
$x$ and its defining rule.
\end{enumerate}
In the elimination of a generator, the word~$w$ must not
contain~$x$.
The congruence conditions in~{\bf i)} allow the other rules
to be used in either direction.
A \emph{Tietze transformation} is a finite sequence of these
operations.
Two finite rewriting presentations are \emph{Tietze equivalent}
if, up to renaming generators, they are connected by a
Tietze transformation.
These transformations preserve the presented monoid up to
isomorphism.

\subsection{A finite convergent full-row presentation}
\label{SS:FullRowPresentation}
Let~$R_n^{\mathrm{let}}$ be the set of rewriting rules obtained
by orienting the relations in~\eqref{eq:CatalanLetterRelations}
from left to right.
By~\cite[Theorem~3.1]{LuoJinZhangCatalan}, the rewriting system
$([n],R_n^{\mathrm{let}})$ is a finite convergent presentation of~$\Catalan_n$.
The system terminates because each rule decreases the
length-lexicographic order induced by~$1<\cdots<n$.

Using the full cores of $N$-tableaux described in
Theorem~\ref{T:SteinFullCore}, we construct a new finite
convergent presentation of~$\Catalan_n$.
For each row~$u\in\Rr_n$, introduce a generator~$r_u$
and set
\[
\RowGen_n:=\{r_u\mid u\in\Rr_n\}.
\]
Let~$T$ be a nonempty $N$-tableau with rows~$u_m,\ldots,u_1$ listed
from top to bottom. Its \emph{row-generator reading} is the
word~$\Rr(T):=r_{u_m}\cdots r_{u_1}$ in~$\RowGen_n^\ast$.
For the empty tableau~$T$, we set~$\Rr(T):=\varepsilon$.
In the computations below, we also allow empty rows
and use the convention~$r_{\varnothing}=\varepsilon$.

\subsubsection{The full-row rewriting system}
\label{SSS:FullRowRewritingSystem}

For nonempty rows~$u,v$, set~$u\triangleleft_{\mathrm f}v$ if and only if~$u\subseteq v$ and~$u-1\subseteq v$.
These conditions characterize full two-row $N$-tableaux
with upper row~$u$ and lower row~$v$.

\begin{lemma}
\label{L:FullRowReadings}
Let~$u_1,\ldots,u_m$ be nonempty rows.
The word~$r_{u_m}\cdots r_{u_1}$ is the row-generator
reading of a full $N$-tableau if and only if
$u_{i+1}\triangleleft_{\mathrm f}u_i$ for every~$1\leq i<m$.
\end{lemma}

\begin{proof}
If the word is the reading of a full $N$-tableau, each
row~$u_{i+1}$ is contained in~$u_i$, and every entry~$x$
of~$u_{i+1}$ lies immediately above~$x-1$ in the tight
positioning.
Hence~$u_{i+1}\subseteq u_i$ and~$u_{i+1}-1\subseteq u_i$.

Conversely, these inclusions imply that each row~$u_{i+1}$
is contained in~$u_i$ and that
$\min(u_i)<\min(u_{i+1})$.
Thus the rows form an $N$-tableau, which is full by
Lemma~\ref{L:LocalFullness}.
\end{proof}

\begin{lemma}
\label{L:TwoRowFullCore}
Let~$u,v\in\Rr_n$ and set~$\A:=u\cap(v+1)$
and~$\B:=u\cup v$. Then
\[
\Rr\bigl(N(uv)^{\mathrm f}\bigr)=r_{\A}r_{\B},
\]
with the empty row omitted.
\end{lemma}

\begin{proof}
We compute the action of~$\Phi(uv)$ on~$[n]_0$ and use
it to recover the rows of its full tableau.
The letters of~$u$ act in increasing order.
For~$y\in u$, the preceding letters fix~$y$,
the letter~$y$ sends it to~$y-1$, and the subsequent
letters fix this new value.
If~$y\notin u$, every letter of~$u$ fixes it.
Thus a row moves a point down by one precisely when
it contains that point, and fixes it otherwise.
In the product~$uv$, the row~$u$ acts first.
A point~$y\in[n]_0$ moves at least once precisely
when~$y\in\B$.
Indeed, if~$y\in u$, it moves under the first row.
Otherwise, it reaches the second row unchanged and
moves precisely when~$y\in v$.
It moves twice precisely when~$y\in u$ and~$y-1\in v$,
equivalently when~$y\in\A$.
No point moves down by more than two, since each row
moves it by at most one.
By Corollary~\ref{C:RowsFromCatalanHeights}, the full
tableau representing~$\Phi(uv)$ therefore has bottom
row~$\B$ and upper row~$\A$, omitted when empty,
with no higher rows.
By Theorem~\ref{T:SteinFullCore}, this tableau
is~$N(uv)^{\mathrm f}$.
Its row-generator reading is therefore~$r_{\A}r_{\B}$,
with the empty row omitted.
\end{proof}

We extend the notation of Lemma~\ref{L:TwoRowFullCore}
to possibly empty rows~$u$ and~$v$.
We call~$(\A,\B)$ the \emph{pair normalization} of~$(u,v)$.
If either row is empty, then~$\A=\varnothing$ and
$r_{\A}r_{\B}=r_ur_v=r_{u\cup v}$.

We define the \emph{full-row rewriting system}
$\FullRow_n:=(\RowGen_n,R_n^{\mathrm{full}})$ by the rules
\begin{equation}
\label{eq:FullRowRule}
\beta_{u,v}\colon
r_ur_v
\fl
r_{u\cap(v+1)}r_{u\cup v}
\qquad\text{whenever }u\ntri_{\mathrm f}v,
\end{equation}
where~$u,v\in\Rr_n$.

By Lemma~\ref{L:TwoRowFullCore}, each rule replaces
a pair of row generators by the row-generator reading
of the full core of~$N(uv)$.
Every source has length~$2$.
Since~$\B$ is nonempty, every target has length~$1$ or~$2$.
The alphabet has~$2^n-1$ generators, and there is at most
one rule for each source of length~$2$.
Hence the system is finite.
For~$u,v\in\Rr_n$, the equality~$(\A,\B)=(u,v)$ holds
if and only if~$u\triangleleft_{\mathrm f}v$.
Since these pairs are excluded from the rules,
every rule is nontrivial.

\begin{example}
\label{E:FullCoreChangesRowPair}
Assume that~$n\geq3$.
The tableau~$N(31)$ has upper row~$3$ and bottom row~$13$.
Its tight column~$(1,3)$ has a gap, so taking the full
core removes the upper entry~$3$.
Thus~$\Rr\bigl(N(31)\bigr)=r_3r_{13}$, and~$
\Rr\bigl(N(31)^{\mathrm f}\bigr)=r_{13}$.
Since~$\{3\}\cap(\{1\}+1)=\varnothing$, the corresponding
full-row rule is~$\beta_{3,1}\colon r_3r_1\fl r_{13}$.
\end{example}

\begin{proposition}
\label{P:FullRowTietzeEquivalence}
The rewriting systems~$([n],R_n^{\mathrm{let}})$
and~$\FullRow_n$ are Tietze equivalent.
In particular, the full-row rewriting system~$\FullRow_n$ presents the Catalan monoid~$\Catalan_n$.
\end{proposition}

\begin{proof}
Start from the letter presentation~$([n],R_n^{\mathrm{let}})$.
For each~$u\in\Rr_n$ with~$\ell(u)\geq2$, adjoin a
generator~$r_u$ with the defining rule~$u\fl r_u$.
For singleton rows, write~$r_i=i$ during the construction.
Let~$u,v\in\Rr_n$ satisfy~$u\ntri_{\mathrm f}v$, and let
$(\A,\B)$ be the pair normalization of~$(u,v)$.
By Lemma~\ref{L:TwoRowFullCore} and
Theorem~\ref{T:SteinFullCore}, the words~$uv$ and~$\A\B$
represent the same Catalan transformation. Hence
\[
r_ur_v\approx uv
\approx_{R_n^{\mathrm{let}}}\A\B
\approx r_{\A}r_{\B},
\]
where~$\approx$ denotes the congruence generated by the
auxiliary defining rules.
We may therefore adjoin the rule~$\beta_{u,v}$ by a Tietze
transformation whenever it is not already present.

We now verify that the source and target of every rule
of~$R_n^{\mathrm{let}}$ are congruent modulo~$R_n^{\mathrm{full}}$,
identifying each letter~$i$ with~$r_i$.
The idempotency rules~$r_ir_i\fl r_i$ already belong
to~$R_n^{\mathrm{full}}$.
For~$i<j$ with~$j-i\geq2$, both~$r_jr_i$ and~$r_ir_j$
reduce to~$r_{\{i,j\}}$ by~\eqref{eq:FullRowRule}.
Thus~$ji\approx_{R_n^{\mathrm{full}}}ij$ whenever~$j-i\geq2$.
For the last two families in~\eqref{eq:CatalanLetterRelations},
first take~$k=i+1$, with~$1\leq i<n$.
The interval word is then~$(i+1)i$, and the two relations are~$i(i+1)i=(i+1)i$ and~$(i+1)i(i+1)=(i+1)i$.
Applying the full-row rule~\eqref{eq:FullRowRule}, we obtain
\[
\begin{aligned}
r_ir_{i+1}r_i
&\fl r_{\{i,i+1\}}r_i
 \fl r_{i+1}r_{\{i,i+1\}},\\
r_{i+1}r_ir_{i+1}
&\fl r_{i+1}r_{\{i,i+1\}}r_{i+1}
 \fl r_{i+1}r_{\{i,i+1\}},\\
r_{i+1}r_i
&\fl r_{i+1}r_{\{i,i+1\}}.
\end{aligned}
\]
Thus the two left-hand sides and their common right-hand side
reduce to the same row word. For~$k>i+1$, consider the letter rule
\[
i\bigl(k(k-1)\cdots i\bigr)\fl k(k-1)\cdots i.
\]
Commute the initial~$i$ past~$k,k-1,\ldots,i+2$
and use the congruence
$i(i+1)i\approx_{R_n^{\mathrm{full}}}(i+1)i$
on the resulting suffix. This gives the target word.
Similarly, for the letter rule
\[
\bigl(k(k-1)\cdots i\bigr)k\fl k(k-1)\cdots i,
\]
commute the final~$k$ past~$i,i+1,\ldots,k-2$
and use the congruence
$k(k-1)k\approx_{R_n^{\mathrm{full}}}k(k-1)$
on the resulting prefix. This again gives the target word.
Hence the source and target of every rule
of~$R_n^{\mathrm{let}}$ are congruent
modulo~$R_n^{\mathrm{full}}$.

The auxiliary defining relations also follow
from~$R_n^{\mathrm{full}}$.
For~$u=x_1\cdots x_k\in\Rr_n$ with~$k\geq2$, successive
applications of~\eqref{eq:FullRowRule} from left to right give
\[
r_{x_1}\cdots r_{x_k}
\fl r_{\{x_1,x_2\}}r_{x_3}\cdots r_{x_k}
\fl^\ast r_u.
\]
Since~$r_{x_i}=x_i$ during the construction, this shows
that~$u$ and~$r_u$ are congruent modulo~$R_n^{\mathrm{full}}$.

We may therefore delete every rule outside~$R_n^{\mathrm{full}}$,
since its source and target are congruent modulo the retained
rules. Finally, renaming each letter~$i$ as~$r_i$ gives
exactly~$\FullRow_n$.
All the families involved are finite, so the sequence
of Tietze operations is finite.
\end{proof}

\begin{proposition}
\label{P:FullRowTermination}
The rewriting system~$\FullRow_n$ is terminating.
\end{proposition}

\begin{proof}
For a row~$u$ and~$x$ in~$[n]$, set~$d_x(u)=1$ when exactly
one of~$x-1$ and~$x$ belongs to~$u$, and set~$d_x(u)=0$
otherwise.  
For~$w=r_{u_1}\cdots r_{u_m}$ in~$\RowGen_n^\ast$, we form
the list~$D_n(w)$ as follows.
We consider the letters~$x=1,\ldots,n$ in increasing order.
For each~$x$, we read the values~$d_x(u_1),\ldots,d_x(u_m)$
from left to right.
We compare words first by length, with shorter words smaller,
and then lexicographically by~$D_n(w)$, with~$0<1$.
Once we know whether~$x-1$ belongs to a row, the value
of~$d_x$ tells us whether~$x$ belongs to it.
Since~$0$ belongs to no row, we can recover each row
from~$D_n(w)$ by considering the letters in increasing order.
Thus the order is total, and it is well founded
because there are only finitely many words of bounded length.

Consider a step that replaces~$r_ur_v$ by~$r_\A r_\B$,
where~$(\A,\B)$ is the pair normalization of~$(u,v)$.
If~$\A=\varnothing$, the resulting word is shorter and
therefore smaller. Suppose that~$\A\neq\varnothing$, so the length
is unchanged. Since the rule is nontrivial, there is a smallest
letter~$x$ that is added to or removed from one of the two rows.
All entries for smaller letters are unchanged. In particular, neither of the two rows gains or loses~$x-1$.
If~$x-1\notin v$, then~$x-1\notin u$, since otherwise~$x-1$ would belong to~$\B$ but not to~$v$, contradicting
the minimality of~$x$.
Thus~$\A$ contains neither~$x-1$ nor~$x$.
The letter~$x$ must belong to~$u$, since otherwise neither
row could change at~$x$.
Hence~$d_x(u)=1$ and~$d_x(\A)=0$.
If~$x-1\in v$, then~$x\in\A$ if and only if~$x\in u$.
Thus~$d_x(\A)=d_x(u)$. The change at~$x$ occurs when~$v$
is replaced by~$\B$. Since~$v\subseteq\B$, this means~$x\notin v$ and~$x\in\B$.
Since $v$ and $\B$ both contain $x-1$, we have
$d_x(v)=1$ and $d_x(\B)=0$.

The positions outside the rewritten pair are unchanged.
For~$x$, the entry~$d_x(u)$ precedes~$d_x(v)$ in the list.
Thus the first changed entry is~$d_x(u)$ in the first case
and~$d_x(v)$ in the second.
In both cases, it decreases from~$1$ to~$0$.
Hence every rewriting step decreases the well-founded order,
and~$\FullRow_n$ is terminating.
\end{proof}

\begin{proposition}
\label{P:UniformFullRowConfluence}
The rewriting system~$\FullRow_n$ is confluent.
\end{proposition}

\begin{proof}
By Proposition~\ref{P:FullRowTermination}, the system is
terminating, so Newman's lemma reduces the proof to local
confluence. It suffices to consider the critical branchings.
Since every source has length~$2$ and determines a unique
rule, these branchings have source~$r_ur_vr_t$, where
$u\ntri_{\mathrm f}v$ and~$v\ntri_{\mathrm f}t$.
We retain all three row positions during the computation,
including those occupied by empty rows.
For~$a,b\subseteq[n]$, we denote by~$\bar\beta_{a,b}$
the path on row words induced by the pair normalization
of~$(a,b)$.
It is the rule~$\beta_{a,b}$ when it applies and the
identity path at~$r_ar_b$ otherwise.
Fix a critical triple~$(u,v,t)$ and set
\[
\begin{aligned}
\A&:=u\cap(v+1), & \B&:=u\cup v, & \C&:=\B\cap(t+1),\\
\HH&:=v\cap(t+1), & \KK&:=v\cup t, & \LL&:=u\cup\HH.
\end{aligned}
\]
On the upper branch, we normalize the left pair, then
the right pair, and finally the left pair again.
On the lower branch, we proceed in the same way,
starting with the right pair.
The last normalization on the upper branch applies
to~$(\A,\C)$ and gives~$\A\cap(\C+1)$ as the first entry.
Since~$\C+1=(\B+1)\cap(t+2)$ and~$\A\subseteq v+1\subseteq\B+1$,
we have
\[
\A\cap(\C+1)=\A\cap(t+2)=u\cap(v+1)\cap(t+2)=:\E.
\]
On the lower branch, normalizing~$(u,\HH)$ gives the
same first entry~$u\cap(\HH+1)=\E$.
The middle entry on the upper branch is
\[
\begin{aligned}
\F:=\A\cup\C
&=\bigl(u\cap(v+1)\bigr)\cup\bigl((u\cup v)\cap(t+1)\bigr)\\
&=\bigl(u\cap(v+1)\bigr)\cup\bigl(u\cap(t+1)\bigr)
  \cup\bigl(v\cap(t+1)\bigr).
\end{aligned}
\]
On the lower branch, normalizing~$(\LL,\KK)$ gives
$\LL\cap(\KK+1)$ as the middle entry.
Since~$\HH\subseteq t+1\subseteq\KK+1$ and~$\LL=u\cup\HH$,
we obtain
\[
\begin{aligned}
\LL\cap(\KK+1)
&=\bigl(u\cap(\KK+1)\bigr)\cup\HH\\
&=\bigl(u\cap(v+1)\bigr)\cup\bigl(u\cap(t+1)\bigr)\cup\HH
 =\F.
\end{aligned}
\]
Finally, the last entries~$\B\cup t$ and~$\LL\cup\KK$ both equal
$\D:=u\cup v\cup t$, since~$\HH\subseteq v$.
We obtain the following diagram, with empty rows omitted.
\[
\xymatrix@C=2em@R=0.5em{
 & r_{\A}r_{\B}r_t
   \ar[r]^{r_{\A}\bar\beta_{\B,t}}
 & r_{\A}r_{\C}r_{\D}
   \ar[dr]^{\bar\beta_{\A,\C}r_{\D}} & \\
r_ur_vr_t
   \ar[ur]^{\beta_{u,v}r_t}
   \ar[dr]_{r_u\beta_{v,t}}
&&& r_{\E}r_{\F}r_{\D} \\
 & r_ur_{\HH}r_{\KK}
   \ar[r]_{\bar\beta_{u,\HH}r_{\KK}}
 & r_{\E}r_{\LL}r_{\KK}
   \ar[ur]_{r_{\E}\bar\beta_{\LL,\KK}} &
}
\]
Thus every critical branching is confluent.
Hence~$\FullRow_n$ is confluent.
\end{proof}

\begin{remark}
The confluence computation in
Proposition~\ref{P:UniformFullRowConfluence} also gives
a quadratic bound on the number of rewriting steps.

We regard the empty row as a letter so that pair
normalization preserves length.
Each output pair~$(\A,\B)$ is fixed by pair normalization,
since~$\A\subseteq\B$ and~$\A-1\subseteq\B$.
The computations on the upper and lower branches apply
to every triple of row supports.
Both branches give the same triple after three applications
of pair normalization.
Since they end by normalizing different pairs, both
adjacent pairs of the resulting triple are fixed.
A fourth application therefore leaves the triple unchanged.
By~\cite[Proposition~4.3.1]{DehornoyGuiraud16}, pair
normalization extends to a quadratic normalization.
It is of class~$(3,3)$, since three applications suffice
to normalize every triple, starting with either pair
\cite[Proposition~3.3.5]{DehornoyGuiraud16}.

Consider a rewriting sequence in~$\FullRow_n$ starting
from a word of length~$s$.
We keep each new empty row and move it past the nonempty
rows to its left by normalizing~$(a,\varnothing)$
to~$(\varnothing,a)$.
The nonempty rows then form the word reached in the
original sequence.
Thus each original step gives at least one nontrivial
step on a word of length~$s$.
By~\cite[Proposition~5.1.1]{DehornoyGuiraud16}, the
resulting sequence has at most~$\binom{s}{2}$ steps.
The same bound holds for the original sequence.
\end{remark}

\begin{theorem}
\label{T:FullRowConvergence}
For every~$n\geq1$, the full-row rewriting system~$\FullRow_n$
is a finite, reduced, and convergent presentation
of the Catalan monoid~$\Catalan_n$.
Moreover:
\begin{enumerate}[\bf i)]
\item Its irreducible words are precisely the row-generator
readings of full $N$-tableaux.
\item For $w=r_{u_m}\cdots r_{u_1}\in\RowGen_n^\ast$, the unique
normal form is
\[
  \NF(w)=\Rr\bigl(N(u_m\cdots u_1)^{\mathrm f}\bigr).
\]
\end{enumerate}
\end{theorem}

\begin{proof}
The alphabet~$\RowGen_n$ is finite, and there is at most
one rule for each source of length~$2$.
Hence the presentation is finite.
Termination and confluence follow from
Propositions~\ref{P:FullRowTermination}
and~\ref{P:UniformFullRowConfluence}, respectively.
Every target is irreducible by
Lemmas~\ref{L:TwoRowFullCore} and~\ref{L:FullRowReadings}.
Moreover, since the rules have distinct sources of length~$2$,
no rule applies to the source of another rule.
Thus the system is reduced.
By Proposition~\ref{P:FullRowTietzeEquivalence},
$\FullRow_n$ presents~$\Catalan_n$, with each
generator~$r_u$ representing~$\Phi(u)$.
For~{\bf i)}, a nonempty word~$r_{u_m}\cdots r_{u_1}$ in~$\RowGen_n^\ast$ is
irreducible if and only if
$u_{i+1}\triangleleft_{\mathrm f}u_i$
for every~$1\leq i<m$.
By Lemma~\ref{L:FullRowReadings}, these are precisely
the row-generator readings of nonempty full $N$-tableaux.
The empty word is the reading of the empty tableau.
For~{\bf ii)}, let~$w=r_{u_m}\cdots r_{u_1}$ in~$\RowGen_n^\ast$ and set
$T:=N(u_m\cdots u_1)^{\mathrm f}$.
By Theorem~\ref{T:SteinFullCore}, $T$ is full and
$\Phi(T)=\Phi(u_m\cdots u_1)$.
Thus~$\Rr(T)$ and~$w$ represent the same Catalan transformation.
By~{\bf i)}, $\Rr(T)$ is irreducible, so convergence gives
$\NF(w)=\Rr(T)$.
\end{proof}

\begin{remark}
The finite convergent presentation of
Theorem~\ref{T:FullRowConvergence} also recovers the known
fact that~$\Catalan_n$ has finite derivation type and is
of type~$\mathrm{FP}_\infty$ on both the left and the right
\cite[Corollary~3.3]{LuoJinZhangCatalan}.
\end{remark}

\subsection{Counting generators and rewriting rules}
\label{SS:FullRowCounts}

We count the generators and rewriting rules of the
full-row presentation~$\FullRow_n$.
Let~$(F_j)_{j\geq0}$ be the \emph{Fibonacci sequence}, defined by
\[
F_0=0,\qquad F_1=1,\qquad F_{j+2}=F_{j+1}+F_j.
\]

\begin{proposition}
\label{P:FullRowCounts}
For~$n\geq1$, the numbers of generators and rewriting rules
of~$\FullRow_n$ are
\[
|\RowGen_n|=2^n-1,
\qquad
|R_n^{\mathrm{full}}|=4^n-2^n+1-F_{2n+1}.
\]
\end{proposition}

\begin{proof}
There are~$2^n-1$ row generators, one for each nonempty
subset of~$[n]$. There are therefore~$(2^n-1)^2$ ordered
pairs of nonempty rows. Each reducible pair gives one rule,
so we count the irreducible pairs and subtract them.
For nonempty rows~$a,b$, the word~$r_ar_b$ is irreducible
precisely when~$a\subseteq b$ and~$a-1\subseteq b$.
For~$m\geq1$, we count the pairs of subsets of~$[m]$
satisfying these inclusions, allowing empty rows.
An entry~$x$ can occur in the upper row~$a$ precisely when
both~$x$ and~$x-1$ occur in the lower row~$b$.

Let~$c_m$ count such pairs with~$m$ absent from the lower
row, and let~$d_m$ count those with~$m$ present in the
lower row.
On~$[1]$, the upper row is empty, since an upper entry~$1$
would require~$0$ below. The lower row is either
$\varnothing$ or~$\{1\}$. Thus~$c_1=d_1=1$.
To pass from~$[m]$ to~$[m+1]$, we keep the old entries in
their rows and decide where to place~$m+1$.
Every pair satisfying the two inclusions on~$[m+1]$ comes
from a unique pair on~$[m]$, obtained by deleting~$m+1$
from both rows.
Each old pair gives one extension in which~$m+1$ is omitted
from both rows. These are precisely the pairs with~$m+1$
absent from the lower row. Hence~$c_{m+1}=c_m+d_m$.
Each old pair also gives one extension in which~$m+1$ is
added only to the lower row.
An extra extension, with~$m+1$ in both rows, is possible
precisely when~$m$ is already in the lower row.
There are~$d_m$ such extra extensions. Hence
\[
d_{m+1}=(c_m+d_m)+d_m=c_{m+1}+d_m.
\]
We prove by induction on~$m$ that~$c_m=F_{2m-1}$
and~$d_m=F_{2m}$.
The case~$m=1$ is immediate.
Suppose that the formulas hold for~$m$. Then
\[
\begin{aligned}
c_{m+1}
&=c_m+d_m
 =F_{2m-1}+F_{2m}
 =F_{2m+1},\\
d_{m+1}
&=c_{m+1}+d_m
 =F_{2m+1}+F_{2m}
 =F_{2m+2}.
\end{aligned}
\]
The total number of such pairs on~$[n]$ is therefore
\[
c_n+d_n=F_{2n-1}+F_{2n}=F_{2n+1}.
\]

Exactly~$2^n$ of these pairs have empty upper row, one for
each possible lower row. Every remaining pair has two
nonempty rows, since~$a\subseteq b$. Thus there are
$F_{2n+1}-2^n$ irreducible pairs of nonempty rows.
The number of rewriting rules is therefore
\[
|R_n^{\mathrm{full}}|
=(2^n-1)^2-\bigl(F_{2n+1}-2^n\bigr)
=4^n-2^n+1-F_{2n+1}.
\]
\end{proof}

\begin{remark}
The Fibonacci number~$F_{2n+1}$ counts the full-row normal
forms of length at most~$2$, or equivalently the full
$N$-tableaux with at most two rows.
Indeed, there is one empty normal form,
there are~$2^n-1$ one-row normal forms, and there are
$F_{2n+1}-2^n$ irreducible pairs.
Their total number is therefore
\[
1+(2^n-1)+(F_{2n+1}-2^n)=F_{2n+1}.
\]
By Corollary~\ref{C:RowsFromCatalanHeights}, this is also
the number of transformations~$\alpha$ in~$\Catalan_n$
satisfying~$y-y\alpha\leq2$ for every~$y\in[n]_0$.
\end{remark}

\begin{example}
For~$1\leq n\leq 6$, the numbers of  generators and
rewriting rules of~$\FullRow_n$ are as follows:
\[
\begin{array}{|c|r|r|r|r|r|r|}
\hline
n & 1 & 2 & 3 & 4 & 5 & 6\\
\hline
|\RowGen_n| & 1 & 3 & 7 & 15 & 31 & 63\\
\hline
|R_n^{\mathrm{full}}| & 1 & 8 & 44 & 207 & 904 & 3800\\
\hline
\end{array}
\]
\end{example}

\subsection{Geodesic row normal forms}
\label{SS:RowGeodesics}

For~$\alpha\in\Catalan_n$, let~$\ell_{\mathrm{row}}(\alpha)$ be the least length of a word over~$\RowGen_n$
representing~$\alpha$. A word~$w\in\RowGen_n^\ast$ representing~$\alpha$ is \emph{geodesic} if~$\ell(w)=\ell_{\mathrm{row}}(\alpha)$, see~\cite[Definition~2.1.11]{DehornoyGuiraud16}.

\begin{proposition}
\label{P:GeodesicRowLength}
For every~$\alpha\in\Catalan_n$, the full-row normal form
of~$\alpha$ is geodesic and
\[
\ell_{\mathrm{row}}(\alpha)
=H(\alpha)
=\max_{0\leq y\leq n}(y-y\alpha).
\]
In particular, every full-row normal form has length
at most~$n$.
\end{proposition}

\begin{proof}
Each row transformation moves a point down by at most one.
Thus a word of length~$k$ representing~$\alpha$ satisfies
$y-y\alpha\leq k$ for every~$y\in[n]_0$.
Hence~$\ell_{\mathrm{row}}(\alpha)\geq H(\alpha)$.

By Theorem~\ref{T:FullRowConvergence}, the full-row normal
form of~$\alpha$ is the row-generator reading of the full
$N$-tableau representing~$\alpha$.
By Corollary~\ref{C:RowsFromCatalanHeights}, this tableau
has exactly~$H(\alpha)$ rows.
The normal form therefore attains the lower bound and
is geodesic.

Finally, $y-y\alpha\leq y\leq n$ for every~$y\in[n]_0$,
so~$H(\alpha)\leq n$.
\end{proof}

\subsection{Comparison with the convergent letter presentation}
\label{SS:ComparisonCatalanPresentations}

We compare the two families of normal forms and explain
how to pass from one to the other.
We also compare the numbers of generators and rewriting rules.

For~$1\leq\ell\leq k\leq n$, set
$b_{k,\ell}:=k(k-1)\cdots\ell$.
Each block is a decreasing sequence of consecutive letters.
By~\cite[Theorem~4.1]{LuoJinZhangCatalan}, the irreducible
words of~$R_n^{\mathrm{let}}$ are precisely~$\varepsilon$
and the products~$b_{k_1,\ell_1}\cdots b_{k_m,\ell_m}$
with~$k_1<\cdots<k_m$ and~$\ell_1<\cdots<\ell_m$.
Thus both the first letters and the last letters of the
blocks increase strictly from one block to the next.

The full-row normal forms describe the same Catalan
elements through full $N$-tableaux.
To obtain the letter normal form from a full-row normal
form, expand each row generator~$r_{x_1\cdots x_k}$
into the increasing letter word~$x_1\cdots x_k$,
then reduce with~$R_n^{\mathrm{let}}$.
Conversely, replace each letter~$i$ by~$r_i$ and reduce
with~$R_n^{\mathrm{full}}$ to obtain the full-row normal form.
Both conversions preserve the represented transformation,
and convergence ensures that their results are the
corresponding normal forms.

\begin{example}
Let~$\alpha$ be the transformation of
Example~\ref{E:RunningCatalanTransformation}.
The rows computed in Example~\ref{E:RunningFullTableauHeights}
give its full-row normal form~$r_4r_{134}$.
Expanding it gives~$4134$, and the letter reductions
\[
4134\fl1434\fl143
\]
give the letter normal form~$143=b_{1,1}b_{4,3}$.
Conversely, replacing the letters of~$143$ by singleton
row generators gives
\[
r_1r_4r_3
\fl r_{14}r_3
\fl r_4r_{134}.
\]
\end{example}

The letter presentation has~$n$ generators and~$n$ idempotency
rules, one for each letter. There is one distant-commutation
rule~$ji\fl ij$ for each pair~$1\leq i<j\leq n$ with~$j-i\geq2$.
Among the~$\binom{n}{2}$ choices of~$i<j$, the~$n-1$ pairs
$(i,i+1)$ are adjacent. This gives
$\binom{n}{2}-(n-1)=(n-1)(n-2)/2$ distant-commutation rules.
Each of the~$\binom{n}{2}$ choices of endpoints
$1\leq\ell<k\leq n$ gives one rule in each interval family.
Hence
\[
|R_n^{\mathrm{let}}|
=
n+\frac{(n-1)(n-2)}{2}+n(n-1)
=
\frac{3n^2-3n+2}{2}.
\]

For~$n\geq2$, the full-row presentation has more generators
and rules than the letter presentation.
However, a single formula defines all full-row rules using union,
intersection, and shift on row supports.
We use this formula to resolve every critical branching
by the same computation on triples of rows.
The multiplier procedures of Section~\ref{S:BiautomaticCatalan}
use the same operations. They multiply a normal form by
a row generator on either side in a single pass.

\section{Biautomatic structures for the Catalan monoid}
\label{S:BiautomaticCatalan}

We construct a biautomatic structure for the Catalan monoid using
explicit left and right multiplication procedures on full-row
normal forms.

\subsection{Automatic and biautomatic structures}
\label{SS:Automaticity}

We recall the definitions of automatic and biautomatic structures
used in this article. Standard references include
\cite{DuncanRobertsonRuskuc99,CainGrayMalheiro19,CainGrayMalheiro15b}.

Let~$\Ar$ be a finite alphabet.
A \emph{finite automaton} over~$\Ar$ is a finite directed
graph whose edges are labelled by letters of~$\Ar$,
with an initial state and a set of accepting states.
It \emph{accepts} a word if that word labels a path, possibly
empty, from the initial state to an accepting state.
A language is \emph{regular} if it is accepted by a
finite automaton.
A \emph{finite-state transducer} is a tuple~$\mathcal T=(Q,\Ar,\Ar,\delta,q_0,F)$, where~$Q$ is a finite set of states, $q_0\in Q$ is the initial
state, $F\subseteq Q$ is the set of accepting states, and
\[
\delta
\subseteq
Q\times(\Ar\cup\{\varepsilon\})
\times(\Ar\cup\{\varepsilon\})\times Q
\]
is the set of transitions.
A transition~$(p,a,b,q)$ is written~$p\xrightarrow{a\mid b}q$.
It reads~$a$ on the input tape, writes~$b$ on the output tape,
and moves from~$p$ to~$q$.
A label~$\varepsilon$ consumes or produces no symbol.
In particular, transitions labelled~$\varepsilon\mid b$ allow
the machine to produce output after the input has been read.
A pair~$(u,v)\in\Ar^\ast\times\Ar^\ast$ is \emph{accepted} if there
is a path from~$q_0$ to an accepting state whose input labels
concatenate to~$u$ and whose output labels concatenate to~$v$.
A relation~$R\subseteq\Ar^\ast\times\Ar^\ast$ is
\emph{rational} if it is accepted by a finite-state transducer.
Thus rational relations allow asynchronous reading of the two
words.
Automatic structures are defined using padded encodings of
relations.
Let~$\$$ be a symbol not in~$\Ar$.
For~$u,v\in\Ar^\ast$, the \emph{right-padded encoding}
$\delta_R(u,v)$ is obtained by appending~$\$$ symbols to the
shorter word until both words have the same length, and then
reading the corresponding symbols as pairs.
The \emph{left-padded encoding}~$\delta_L(u,v)$ is defined in
the same way, with padding added on the left.
Both encodings are words over the alphabet~$(\Ar\cup\{\$\})\times(\Ar\cup\{\$\})$.
For a relation~$R\subseteq\Ar^\ast\times\Ar^\ast$, write
\[
R\delta_R
:=
\{\delta_R(u,v)\mid(u,v)\in R\},
\qquad
R\delta_L
:=
\{\delta_L(u,v)\mid(u,v)\in R\}.
\]
These are languages over the padded alphabet.

Let~$\M$ be a monoid generated by~$\Ar$, and let
$L\subseteq\Ar^\ast$ be a regular language representing every
element of~$\M$.
For words~$u$ and~$v$ in~$\Ar^\ast$, we write~$u=_{\M}v$ if they
represent the same element of~$\M$.
For~$a\in\Ar\cup\{\varepsilon\}$, define
\[
L_a
:=
\{(u,v)\in L\times L\mid ua=_{\M}v\},
\qquad
{}_aL
:=
\{(u,v)\in L\times L\mid au=_{\M}v\}.
\]
The relations~$L_a$ and~${}_aL$ describe right and left
multiplication by~$a$, respectively.
For~$a=\varepsilon$, both describe equality of the elements
represented by words in~$L$.
The pair~$(\Ar,L)$ is an \emph{automatic structure} for~$\M$
if, for every~$a$ in~$\Ar\cup\{\varepsilon\}$, the language
$L_a\delta_R$ is regular.
It is a \emph{biautomatic structure} if, for every such~$a$,
all four languages~$L_a\delta_R$,~${}_aL\delta_R$,~$L_a\delta_L$, and~${}_aL\delta_L$ are regular.
The monoid~$\M$ is \emph{automatic}, respectively
\emph{biautomatic}, if it admits such a structure.
We say that~$(\Ar,L)$ is a structure \emph{with uniqueness}
if every element of~$\M$ has exactly one representative
in~$L$.
In this case, $L$ is a \emph{regular cross-section} of~$\M$,
and~$L_\varepsilon={}_\varepsilon L=\{(u,u)\mid u\in L\}$.

To establish biautomaticity, we construct transducers for
the multiplier relations and bound the difference between
the lengths of their input and output words.
The following criterion gives regularity of both padded
encodings. It is stated in
\cite[Proposition~2.3]{CainGrayMalheiro15b} and follows
from~\cite[Corollary~2.5]{FS93} and
\cite[Proposition~4]{HT05}.

\begin{proposition}
\label{prop:rational-to-regular}
Let~$R\subseteq\Ar^\ast\times\Ar^\ast$ be a rational relation.
If there exists a constant~$k\geq0$ such that
\[
\bigl|\ell(u)-\ell(v)\bigr|\leq k
\qquad\text{for every }(u,v)\in R,
\]
then the languages~$R\delta_R$ and~$R\delta_L$ are regular.
\end{proposition}

\subsection{Normal forms}
\label{SS:FullRowNormalForms}

Let
\[
L_n
:=
\{\varepsilon\}
\cup
\left\{
r_{u_m}\cdots r_{u_1}
\ \middle|\
m\geq1,\quad
u_1,\ldots,u_m\in\Rr_n,\quad
u_{i+1}\triangleleft_{\mathrm f}u_i
\text{ for }1\leq i<m
\right\}.
\]
By Theorem~\ref{T:FullRowConvergence}, this is precisely the
language of irreducible words.
Its words are the row-generator readings of full $N$-tableaux,
and every element of~$\Catalan_n$ has exactly one representative
in~$L_n$.

\begin{lemma}
\label{L:RegularFullRowNormalForms}
The language~$L_n$ is recognized by a deterministic finite
automaton with~$2^n+1$ states.
\end{lemma}

\begin{proof}
Consider a finite automaton with an initial state~$q_0$,
a state for each row in~$\Rr_n$, and a rejecting sink.
Reading~$r_u$ from~$q_0$ leads to the state~$u$.
From a row state~$u$, reading~$r_v$ leads to~$v$ if
$u\triangleleft_{\mathrm f}v$, and to the sink otherwise.
The sink loops on every symbol.
Every state except the sink is accepting.

The automaton accepts the empty word and exactly those
nonempty words whose adjacent rows satisfy
$\triangleleft_{\mathrm f}$.
It therefore recognizes~$L_n$.
Since~$|\Rr_n|=2^n-1$, the automaton has~$2^n-1$ row states.
Together with the initial state~$q_0$ and the rejecting sink,
this gives~$2^n+1$ states.
\end{proof}

For~$v\in\Rr_n$, denote the right and left multiplier
relations of~$L_n$ by~$(L_n)_{r_v}$ and~${}_{r_v}L_n$,
respectively.
We construct finite-state transducers for these relations
in the following subsections.

\subsection{Right multiplication}
\label{SS:FullRowRightMultiplication}

Fix~$v$ in~$\Rr_n$ and a normal word
$w=r_{u_m}\cdots r_{u_1}$ in~$L_n$.
We compute the normal form of~$wr_v$ by processing the rows
from right to left.
Set~$\D_0=v$ and, for~$i=1,\ldots,m$, define~$\D_i:=u_i\cap(\D_{i-1}+1)$ and~$\B_i:=u_i\cup\D_{i-1}$.
Thus the pair normalization replaces~$r_{u_i}r_{\D_{i-1}}$
by~$r_{\D_i}r_{\B_i}$.
The row~$\B_i$ is produced on the right, while~$\D_i$
is carried to the next position.
The carry may be empty.

\begin{lemma}
\label{L:FullRowRightMultiplier}
With this notation,
$\NF(wr_v)=r_{\D_m}r_{\B_m}\cdots r_{\B_1}$,
where the empty carry is omitted. Moreover,
\[
0\leq\ell\bigl(\NF(wr_v)\bigr)-\ell(w)\leq1.
\]
\end{lemma}

\begin{proof}
If~$m=0$, the normal form is~$r_v$, so both assertions hold.
Suppose that~$m\geq1$.
Successive pair normalizations from right to left give
$wr_v=_{\Catalan_n}r_{\D_m}r_{\B_m}\cdots r_{\B_1}$.
We verify that the resulting word is normal.
For~$1\leq i<m$, the construction gives
$\D_i\subseteq u_i$ and~$\D_i-1\subseteq\D_{i-1}$.
Since~$w$ is normal, one also has
$u_{i+1}\subseteq u_i$ and~$u_{i+1}-1\subseteq u_i$.
Hence
\[
\begin{aligned}
\B_{i+1}
&=u_{i+1}\cup\D_i\subseteq u_i\subseteq\B_i,\\
\B_{i+1}-1
&=(u_{i+1}-1)\cup(\D_i-1)
  \subseteq u_i\cup\D_{i-1}=\B_i.
\end{aligned}
\]
For the first pair, one has
$\D_m\subseteq u_m\subseteq\B_m$
and~$\D_m-1\subseteq\D_{m-1}\subseteq\B_m$.
Thus, after the empty carry is omitted, every adjacent
pair satisfies~$\triangleleft_{\mathrm f}$.
The resulting word is therefore the normal form of~$wr_v$.
Each~$\B_i$ contains the nonempty row~$u_i$.
Hence every~$\B_i$ is nonempty, and only~$\D_m$ may be
omitted.
The output therefore has length~$m$ or~$m+1$.
\end{proof}

For a word~$w=r_{u_m}\cdots r_{u_1}\in\RowGen_n^\ast$, write
$w^{\mathrm{rev}}:=r_{u_1}\cdots r_{u_m}$
and~$\varepsilon^{\mathrm{rev}}:=\varepsilon$.
This reverses the sequence of row generators.
Set~$L_n^{\mathrm{rev}}:=\{w^{\mathrm{rev}}\mid w\in L_n\}$.
This language is regular. Indeed, the automaton of
Lemma~\ref{L:RegularFullRowNormalForms} recognizes it when
the compatibility condition~$u\triangleleft_{\mathrm f}v$
is replaced by~$v\triangleleft_{\mathrm f}u$.

For a relation~$R$ on~$\RowGen_n^\ast$, set
\[
R^{\mathrm{rev}}
:=
\{(w^{\mathrm{rev}},z^{\mathrm{rev}})
  \mid(w,z)\in R\}.
\]
Rational relations are closed under simultaneous reversal
\cite[Remark~2.4]{CainGrayMalheiro15b}.

\begin{proposition}
\label{P:RationalFullRowRightMultiplier}
For every~$v\in\Rr_n$, the relation~$(L_n)_{r_v}$ is
rational.
For every~$(w,z)\in(L_n)_{r_v}$, one has
\[
0\leq\ell(z)-\ell(w)\leq1.
\]
\end{proposition}

\begin{proof}
Fix~$v\in\Rr_n$.
We first construct a transducer acting on reversed words.
Its carry states are the subsets of~$[n]$, including the
empty set.
Add a state~$q_f$ with no outgoing transitions.
The initial carry is~$v$, and~$q_f$ is the unique accepting
state.
For~$\D\subseteq[n]$ and~$u\in\Rr_n$, add the transitions
\[
\D\xrightarrow{r_u\mid r_{u\cup\D}}u\cap(\D+1),
\qquad
\D\xrightarrow{\varepsilon\mid r_{\D}}q_f.
\]
In the second transition, the output is~$\varepsilon$
when~$\D=\varnothing$.
To restrict the input to~$L_n^{\mathrm{rev}}$, take the
product with a finite automaton recognizing this language.
The states are pairs consisting of a carry-machine state
and an input-automaton state.
A transition reading~$r_u$ also follows the corresponding
transition in the input automaton. A transition reading
$\varepsilon$ leaves the input-automaton state unchanged.
A product state is accepting precisely when its first
component is~$q_f$ and its second component is accepting.
The resulting transducer is finite.
On input~$w^{\mathrm{rev}}=r_{u_1}\cdots r_{u_m}$,
the machine follows the carries~$\D_0,\ldots,\D_m$ and
outputs~$r_{\B_1}\cdots r_{\B_m}r_{\D_m}$,
with the empty carry omitted.
By Lemma~\ref{L:FullRowRightMultiplier}, this is the
reverse of~$\NF(wr_v)$.
Thus the transducer recognizes
$((L_n)_{r_v})^{\mathrm{rev}}$.
Closure under simultaneous reversal proves that
$(L_n)_{r_v}$ is rational.
The length bound follows from the same lemma.
\end{proof}

\subsection{Left multiplication}
\label{SS:FullRowLeftMultiplication}

Fix~$v\in\Rr_n$ and~$w=r_{u_m}\cdots r_{u_1}\in L_n$.
For left multiplication, we process the rows from left
to right.
Set~$\C_m=v$ and, for~$i=m,m-1,\ldots,1$, define~$\A_i:=\C_i\cap(u_i+1)$ and~$\C_{i-1}:=\C_i\cup u_i$.
Thus the pair normalization replaces~$r_{\C_i}r_{u_i}$
by~$r_{\A_i}r_{\C_{i-1}}$.
The row~$\A_i$ is produced on the left, while~$\C_{i-1}$
is carried to the next position.

\begin{lemma}
\label{L:FullRowLeftMultiplier}
With this notation,
$\NF(r_vw)=r_{\A_m}\cdots r_{\A_1}r_{\C_0}$,
with empty rows omitted. Moreover,
\[
0\leq\ell\bigl(\NF(r_vw)\bigr)-\ell(w)\leq1.
\]
\end{lemma}

\begin{proof}
If~$m=0$, both assertions follow from
$\NF(r_v)=r_v$.
Suppose that~$m\geq1$.
Applying the pair normalizations successively from left
to right gives
$r_vw=_{\Catalan_n}r_{\A_m}\cdots r_{\A_1}r_{\C_0}$.
We verify that the resulting word is normal.
For~$1\leq i<m$, one has
$\C_i=\C_{i+1}\cup u_{i+1}$.
Since~$w$ is normal,
$u_{i+1}\subseteq u_i$ and~$u_{i+1}-1\subseteq u_i$.
It follows that~$u_{i+1}\subseteq\C_i\cap(u_i+1)=\A_i$.
For~$1\leq i<m$, the row~$\A_i$ is nonempty, since it
contains~$u_{i+1}$.
Only~$\A_m$ may be empty.
Moreover, $\A_{i+1}\subseteq\C_{i+1}\subseteq\C_i$
and~$\A_{i+1}-1\subseteq u_{i+1}\subseteq u_i$, so
$\A_{i+1}\subseteq\C_i\cap(u_i+1)=\A_i$.
We also have~$\A_{i+1}-1\subseteq u_{i+1}\subseteq\A_i$.
For the last pair, $\A_1\subseteq\C_0$ and
$\A_1-1\subseteq u_1\subseteq\C_0$.
After omitting~$\A_m$ if it is empty, every adjacent pair
satisfies~$\triangleleft_{\mathrm f}$.
The resulting word is therefore the normal form of~$r_vw$.
Since~$\C_0$ contains~$v$, this normal form has length~$m$
or~$m+1$.
\end{proof}

\begin{proposition}
\label{P:RationalFullRowLeftMultiplier}
For every~$v\in\Rr_n$, the relation~${}_{r_v}L_n$ is
rational.
For every~$(w,z)\in{}_{r_v}L_n$, one has
\[
0\leq\ell(z)-\ell(w)\leq1.
\]
\end{proposition}

\begin{proof}
Fix~$v\in\Rr_n$.
Consider a transducer whose carry states are the nonempty
rows, together with a state~$q_f$ having no outgoing
transitions.
The initial carry is~$v$, and~$q_f$ is the unique accepting
state.
For~$\C$ and~$u$ in~$\Rr_n$, add the transitions
\[
\C\xrightarrow{r_u\mid r_{\C\cap(u+1)}}\C\cup u,
\qquad
\C\xrightarrow{\varepsilon\mid r_{\C}}q_f.
\]
In the first transition, an empty output row gives
the label~$\varepsilon$.
Restrict the input to~$L_n$ by taking the product with
the automaton of Lemma~\ref{L:RegularFullRowNormalForms},
as in the proof of Proposition~\ref{P:RationalFullRowRightMultiplier}.
Final transitions are permitted only when that automaton
is in an accepting state.
On input~$w=r_{u_m}\cdots r_{u_1}$, the transducer
follows the carries~$\C_m,\ldots,\C_0$ and outputs
$r_{\A_m}\cdots r_{\A_1}r_{\C_0}$,
with empty rows omitted.
By Lemma~\ref{L:FullRowLeftMultiplier}, this is
$\NF(r_vw)$.
The recognized relation is therefore~${}_{r_v}L_n$,
which proves rationality.
The same lemma gives the length bound.
\end{proof}

\begin{example}
For~$n=3$, take~$w=r_2r_{12}$ and~$v=3$,
so~$u_1=12$ and~$u_2=2$.
The two procedures give
$\NF(wr_3)=r_2r_{123}$ and
$\NF(r_3w)=r_3r_{23}r_{123}$.
In the right multiplication procedure, the first update
gives~$\D_1=\varnothing$ and~$\B_1=123$.
The second gives~$\D_2=\varnothing$ and~$\B_2=2$.
In the left multiplication procedure, the successive
outputs are~$\A_2=3$ and~$\A_1=23$, and the final carry
is~$\C_0=123$.
\end{example}

\subsection{Biautomaticity}
\label{SS:FullRowBiautomaticity}
The explicit left and right multiplication procedures on full-row
normal forms yield a biautomatic structure with uniqueness
for~$\Catalan_n$.

\begin{theorem}
\label{T:FullRowBiautomaticity}
For every~$n\geq1$, the pair~$(\RowGen_n,L_n)$ is a
biautomatic structure with uniqueness for~$\Catalan_n$.
\end{theorem}

\begin{proof}
The language~$L_n$ is regular by
Lemma~\ref{L:RegularFullRowNormalForms}.
By Theorem~\ref{T:FullRowConvergence}, every element
of~$\Catalan_n$ has a unique representative in~$L_n$.
For every~$v\in\Rr_n$, Propositions
\ref{P:RationalFullRowRightMultiplier} and
\ref{P:RationalFullRowLeftMultiplier} show that
$(L_n)_{r_v}$ and~${}_{r_v}L_n$ are rational,
with length difference bounded by~$1$.
Proposition~\ref{prop:rational-to-regular} therefore gives
regularity of their left-padded and right-padded encodings.
For the identity multiplier, uniqueness gives
\[
(L_n)_\varepsilon
=
{}_\varepsilon L_n
=
\{(w,w)\mid w\in L_n\}.
\]
Both padded encodings are obtained from~$L_n$ by replacing
each letter~$a$ with~$(a,a)$, and are therefore regular.
Hence~$(\RowGen_n,L_n)$ is a biautomatic structure
with uniqueness.
\end{proof}

\subsection{Computing with full-row normal forms}
\label{S:AlgorithmicConsequences}

We first give bounds on the numbers of states and transitions of the multiplier transducers.
By iterating the left and right multiplier procedures,
we can normalize row words, compute products, and search for witnesses to one-sided divisibility.

\begin{corollary}
\label{C:FullRowMachineBounds}
For each row generator, the left and right multiplier
transducers have~$O(4^n)$ states and~$O(8^n)$ transitions.
\end{corollary}

\begin{proof}
Each carry machine has at most~$2^n$ carry states and one final
state. The input automata for~$L_n$ and~$L_n^{\mathrm{rev}}$
each have~$2^n+1$ states. Each product transducer therefore
has at most~$(2^n+1)^2$ states. Each of these states has at
most~$2^n-1$ transitions reading a row and at most one final
transition. This gives~$O(8^n)$ transitions.
For the right multiplier, simultaneous reversal adds at most
one initial state and one transition for each former accepting
state. The same asymptotic bounds hold for the resulting
transducer.
\end{proof}

\begin{corollary}
\label{C:FullRowNormalizationBounds}
Let~$w\in\RowGen_n^\ast$ have length~$s$, and let~$p,q\in L_n$
have lengths~$k$ and~$m$, respectively.
\begin{enumerate}[\bf i)]
  \item The normal form of~$w$ can be computed using at
  most~$ns$ pair normalizations.
 \item The normal form of~$pq$ can be computed using at
  most~$n\min(k,m)$ pair normalizations.
\item For fixed~$n$, normalization and the word problem take
time linear in the total input length. The same bound holds
for testing idempotency and deciding each of Green's
equivalence relations.
\end{enumerate}
\end{corollary}

\begin{proof}
Write~$w=r_{v_1}\cdots r_{v_s}$ and set~$w_0=\varepsilon$.
For~$1\leq i\leq s$, compute~$w_i:=\NF(w_{i-1}r_{v_i})$
using Lemma~\ref{L:FullRowRightMultiplier}. By induction,
$w_i$ is the normal form of the prefix~$r_{v_1}\cdots r_{v_i}$.
By Proposition~\ref{P:GeodesicRowLength}, each intermediate
normal form has at most~$n$ rows. Each application uses at
most one pair normalization per input row. The~$s$
applications give the bound~$ns$ in~{\bf i)}.
It suffices to store the current and next normal forms and
the carried row. For a word on the standard letter generators,
read each letter~$x$ as~$r_x$.

To compute~$\NF(pq)$, we can start with~$p$ and apply the right
multipliers for the rows of~$q$ in order. This uses~$m$
applications. By Lemma~\ref{L:FullRowLeftMultiplier}, we can
also start with~$q$ and apply the left multipliers for the rows
of~$p$ in reverse order. This uses~$k$ applications. Each
application uses at most~$n$ pair normalizations. Taking the
smaller of the bounds~$nm$ and~$nk$ proves~{\bf ii)}.

For~{\bf iii)}, fix~$n$. Each multiplier application
takes constant time. Normalization uses one application per
input generator and therefore takes linear time. We solve the
word problem by normalizing both input words and comparing
their normal forms. Since each normal form has at most~$n$
rows, the comparison takes constant time. The total time is
linear in the sum of the two input lengths.

To test idempotency, we compute the normal form~$z$ of the
input word and check whether~$\NF(zz)=z$. Computing~$\NF(zz)$
by~{\bf ii)} and comparing it with~$z$ take constant
time, since~$z$ has at most~$n$ rows. Since~$\Catalan_n$ is
$\mathcal J$-trivial~\cite{GanyushkinMazorchuk11}, every Green
equivalence class is a singleton. The word-problem algorithm
therefore decides each of Green's equivalence relations within
the same time bound.
\end{proof}

Consider the right and left Cayley graphs of~$\Catalan_n$
with respect to the row generators.
We identify their vertices with the full-row normal
forms in~$L_n$.
For~$w\in L_n$ and~$r_v\in\RowGen_n$, their edges are
\[
w\xrightarrow{r_v}\NF(wr_v)
\qquad\text{and}\qquad
w\xrightarrow{r_v}\NF(r_vw),
\]
respectively. We allow paths of length zero.

\begin{corollary}
\label{C:FullRowOneSidedDivisibility}
Let~$w,z\in L_n$ be the normal forms of~$\alpha,\beta\in\Catalan_n$,
respectively. The equation~$\alpha\rho=\beta$ has a solution
if and only if there is a path from~$w$ to~$z$ of length at
most~$\ell(z)$ in the right Cayley graph. The same criterion
holds for~$\lambda\alpha=\beta$ in the left Cayley graph.
In either case, a shortest such path gives a shortest word
over~$\RowGen_n$ representing a solution.
\end{corollary}

\begin{proof}
A walk from~$w$ to~$z$ gives a solution of the corresponding
equation. Its labels are read in order in the right Cayley
graph and in reverse order in the left Cayley graph.
Conversely, a word representing a solution gives a walk of
the same length in the corresponding graph. Deleting cycles
gives a path of at most that length.

By Lemmas~\ref{L:FullRowRightMultiplier}
and~\ref{L:FullRowLeftMultiplier}, multiplication by a row
generator on either side preserves or increases the length
of the normal form. Let~$p,q\in L_n$.
Applying the right multipliers for the rows of~$q$ to~$p$
in order gives~$\ell(p)\leq\ell(\NF(pq))$.
Applying the left multipliers for the rows of~$p$ to~$q$
in reverse order gives~$\ell(q)\leq\ell(\NF(pq))$.
If~$q$ is the normal form of a solution of~$\alpha\rho=\beta$,
then~$\NF(wq)=z$, so~$\ell(q)\leq\ell(z)$.
Similarly, if~$p$ is the normal form of a solution
of~$\lambda\alpha=\beta$, then~$\NF(pw)=z$,
so~$\ell(p)\leq\ell(z)$.
In either case, the normal form of a solution gives a walk,
and hence a path, of length at most~$\ell(z)$.

A breadth-first search from~$w$ through depth~$\ell(z)$
therefore decides solvability. If the search reaches~$z$,
the path it finds gives a shortest solution word. Any
shorter solution word would give a shorter path.
\end{proof}

\begin{small}
\renewcommand{\refname}{\Large\textsc{References}}
\bibliographystyle{plain}
\bibliography{biblioCURRENT}
\end{small}

\quad

\vfill
\begin{flushright}
\begin{small}
\noindent \textsc{Nohra Hage} \\
\url{nohra.hage@univ-catholille.fr} \\
ICL, Junia, Université Catholique de Lille,\\
 LITL, F-59000 Lille, France\\
\end{small}
\end{flushright}

\vspace{0.25cm}

\begin{small}---\;\;\today\;\;-\;\;\hhmm\;\;---\end{small} \hfill
\end{document}